\documentclass[12pt]{amsart}
\PassOptionsToPackage{hypertexnames=false}{hyperref}
\usepackage{omri_commands}

\begin{document}

\title{On Forni's Conjecture for Horocycle invariant measures}
\author{Omri Nisan Solan}
\thanks{The author acknowledges the support of Institute for Advanced Study and the Kovner Foundation.}

\begin{abstract}
  We announce a resolution to a conjecture of Forni about a classification of Horocycle invariant measures on the space of translation surfaces. The proof depends on an a result in preparation of 9 authors showing the lyapunov simplicity of affine invariant submanifolds.
\end{abstract}

\maketitle

\section{Introduction}
Let $\vec k = (k_i)_{i=1}^r$ be a vector of positive integers and $\cH(\vec k)$ be the moduli space of translation surfaces with genus $\frac{\sum_{i=1}^r k_i}2$ and distinct singular point $(P_i)_{i=1}^r$ such that $P_i$ has $2\pi(k_i+1)$ radians. 
Let $\cH^1(\vec k)$ be the moduli space of those surfaces with area $1$. 
This space is an orbifold. It has an action by the group $\SL_2(\RR)$. 
In \cite{masur1982interval,veech1982gauss} Masur and Veech (separately) prove that this space has a smooth ergodic probability measure. 
Let $g_t = \begin{pmatrix}
  e^{t}&0\\0&e^{-t}
\end{pmatrix}$, $u(s) = \begin{pmatrix}
  1&s\\0&1
\end{pmatrix}$, and $B$ the group generated by those matrices for all $t,s$, that is, the upper triangular matrices with positive diagonal. 
Eskin and Mirzakhani~\cite{eskin2018invariant} gave the following measure classification result.
\begin{theorem}\label{thm:eskin-mirzakhani}
  Every $B$-invariant and ergodic probability measure on $\cH^1(\vec k)$ is $\SL_2(\RR)$-invariant, and is the unique \emph{affine measure} $m_{\cM}$ on an \emph{affine invariant submanifold} $\cM\subseteq \cH^1(\vec k)$.
\end{theorem}

While this theorem was revolutionary for the field, an extension was needed for an application to counting periodic orbits (see \cite[Theorem~2.12]{eskin2015isolation} and \cite[Corollary~1.5]{forni2021limits}). The extension was formulated to a conjecture by Forni \cite[Conjecture~1.4]{forni2021limits}, and is the main purpose of this announcement. 


\begin{theorem}\label{thm: main}
  Let $\mu$ be a $u$-invariant and ergodic probability measure on $\cH^1(\vec k)$. Let $\cM$ be the minimal $\SL_2(\RR)$-affine suborbifold of $\cH^1(\vec k)$ containing the support of $\mu$. Assume that $\cM$ is Lyapunov simple.
  Then $g_t.\mu\xrightarrow[\text{weak-}*]{t\to \infty}m_\cM$. 
  In addition, one of the following holds:
  \begin{enumerate}
    \item $\mu = m_\cM$, 
    \item $g_t.\mu\xrightarrow[\text{weak-}*]{t\to -\infty}0$.
    \item $g_t.\mu\xrightarrow[\text{weak-}*]{t\to -\infty}m_{\cM'}$ for some affine invariant suborbifold $\cM'\subsetneq\cM$.
  \end{enumerate}
\end{theorem}
That is, if $\mu$ is not $g_t$-invariant (in which case it is classified by Theorem \ref{thm:eskin-mirzakhani}), then it is in the process of escaping from $\cM' \subsetneq \cM$ along the $g_t$ action, where $\cM'$ is either an affine invariant suborbifold or the cusp. 

We use results of Eskin and Mirzakhani~\cite{eskin2018invariant}, Eskin, Mirzakhani and Mohammadi~\cite{eskin2015isolation}, and Eskin, Filip and Wright~\cite{eskin2018algebraichull} as black boxes. We also use ideas from the last paper.

The following theorem combines results of Eskin, Filip and Wright~\cite{eskin2018algebraichull} with work in preparation by Arana-Herrera, DeWitt, Eskin, Gadre, Guti\'errez-Romo, Lima, Matheus, Rafi and Schleimer~\cite{ninesimplicity}.
\begin{theorem}
  For every affine invariant submanifold $\cM$, the bundle obtained as the image of real part of the tangent bundle in the absolute cohomology $p(T_\RR\cM)$ has a simple lyapunov spectrum with respect to the $g_t$-action and the affine measure $m_{\cM}$.
\end{theorem}
For the case of a connected component of a stratum, see Avila and Viana~\cite{simp1}.

\subsection{AI declaration}
This project was first announced in January 2026 \cite{IAStalk}. 
All of the main ideas are human-discovered. 
The main reason for the announcement is the wake of AI proofs for Forni's conjecture or consequences of it. 
\section{The drift argument and difficulties}
The proof of Theorem \ref{thm: main} uses ideas from Ratner's proof of her measure classification theorem~\cite{Ratner}.
It can be seen as iteratively obtaining more invariance, until we get $g_t$-invariance, in which case we can use Eskin-Mirzakhani. 

Ideally (as in the homogeneous setting) the simplest step of Ratner's strategy uses a uniform version of Birkhoff's ergodic theorem.
\begin{theorem}
  For $\mu$-almost every $x\in \cH^1(\vec k)$,
  \[u({\rm Unif}([0,S])).x = \frac{1}{S}\int_{0}^S\delta_{u(s).x}\xrightarrow[\text{weak-}*]{S\to \infty}\mu. \]
  Such points are called \emph{generic}.
\end{theorem}
A simple corollary is a similar convergence of $u({\rm Unif}([(1-\varepsilon)S,S])).x$ for every $\varepsilon\in (0, 1]$. 
In the spirit of Egorov's theorem, for the purpose of this introduction, we assume that any convergence is uniform and any property passes nicely to limits. 

The \emph{controlled drift phenomenon} for two close generic points $x,x'$ with $d(x,x') < \delta$ is quatitative way to state that two orbits deviate from one another slowly. 

For some value $S>0$ there is a map $f:[0,1]\times \cH^1(\vec k)\to \cH^1(\vec k)$ such that each map $f(\sigma, -)$ 
\begin{enumerate}
  \item 
  commutes with the $u$ action,
  \item is not a multiplication by $u(s)$ for any $s$,
  \item as $\delta\to 0$, a partial limit of $f$ exists and still satisfies these properties. 
  \item 
  for every $s\in [0,S]$, we have a bound on the distance $d(f(s/S, u(s).x), u(s + o_\delta(S)).x') = o_\delta(1)$. 
\end{enumerate}
From now on we write such a bound on the distance by $f(s/S, u(s).x) \stackrel{\delta\to 0}{\sim} u(s + o_\delta(S)).x'$. 

Fix some $\varepsilon>0$. 
One can see that \[f_*(1, u({\rm Unif}[(1-\varepsilon)S, S]).x)\stackrel{\varepsilon\to 0}{\sim}u({\rm Unif}[(1-\varepsilon)S, S]).x'. \]
However, both 
\[u({\rm Unif}[(1-\varepsilon)S, S]).x, \quad u({\rm Unif}[(1-\varepsilon)S, S]).x'\quad \stackrel{\delta\to 0}{\sim}\quad\mu\] 
are close to $\mu$, and thus obtain a $\mu\stackrel{\varepsilon\to 0}{\sim}f_*(1, \mu)$. 
Similarly, $\mu\stackrel{\varepsilon\to 0}{\sim}f_*(\sigma, \mu)$ for every $\sigma \in [0,1]$. 
Taking limit as $\varepsilon, \delta\to 0$ we obtain an invariance of $\mu$ under a new family of transformations. Ideally, we would extend the group under which $\mu$ is invariant with these $f(\sigma, -)$, and repeat the process with ergodic theorem for the bigger action. 

There are several difficulties with this approach, which we explain below. 
Difficulty $2$ has already appeared in Ratner's work~\cite{Ratner} and its resolution is one of the main novelties in her paper. The other difficulties stem from the non-homogeneous nature of the $g_t$-action, and the most fundamental of them is Difficulty $3$.

\noindent\textbf{Difficulty 1: not a group action.}
The invariances we encounter are not under a group invariance - instead, it means that the leafwise measures under certain foliations in the expanding directions. 
We introduce a new framework to study this kind of invariance, in which the drift argument is nicely formalized. 

\noindent\textbf{Difficulty 2: drift lies in bad directions.}
For us to control the drift, the invariance must lie in the expanding foliation (in Ratner's work, expanding subgroup). However, the drift itself may not be in a the expanding direction. It may be in the $g_t$-direction - in which case we obtain $g_t$-invariance, use Eskin-Mirzakhani, and finish the proof. But (only in the case where we have more then only $u(s)$-invariance) the drift may also be in other directions. This difficulty apears already in Ratner's work, and we use her solution. Suppose that a pair of generic points $x,x'$ has bad drift. This gives a geometric obstruction for the location of the points. The geometric obstruction takes the following form: if $x, x'$ remain $O(1)$-close after application of $g_{-t}$, then the displacement of $g_{-t}x$ and $g_{-t}x'$ must lie in a specific subspace of the tangent bundle. Then we use this geometric argument to prove a covering argument to show that $g_{-t}.\mu\to 0$. 

\noindent\textbf{Difficulty 3: Oscillations in drift.}
This difficulty is the most fundamental one: the drift is not controlled. 
If $x,x'$ remain $O(1)$-close under $g_{-t}$, the two points $u(s).x$, $u(s')x'$ are naturally connected by a path in the expanding horospheres going from $u(s).x$ close to $u(s')x'$. However, as $s \in [0, e^{2t}]$ varies, the length of the path may have multiplicative oscillations of size $e^{O(\sqrt t)}$ \cite{alsaqban2025central}.

The main novelty of our approach is the method required for handling this problem:
Suppose that $\cM$ is the minimal affine invariant manifold containing the support of $\mu$.
We lift the measure to an infinite measure on a larger space $\tiF$ with a map $\tiF\to \cM$.
The space $\tiF$ is essentially an $\RR^d$-bundle over $\cM$ and $\timu$ is the integral of the Lebesgue fiber measure over $\mu$ (thereby $\timu$ is infinite). 

Recurrence in $\tiF$ will impose both recurrence in $\mu$, but also the following property. 
For lifts $\tix, \tix'$ of two points $x,x'\in \cM$ to some compact subset of $\tiF$, if $u(s).\tix$ lies in a compact subset, then the oscillations discussed above do not occur. 
More concretely, in the setting discussed above, in the controlled drift phenomenon,
the $\RR^d$-coordinate of $u(x).\tix$ may oscillate wildly. However, there is still a function $f:[0,1]\times \tiF\to \tiF$ such that the point $f(s/e^t, u(s).\tix)$ is close to the $u([0,e^t]).\tix'$ orbit. Since this $f$ may move points more the further they are in the $\RR^d$-coordinate, this captures the oscillation phenomenon. 
We show that for $s\in [0,e^{2t}]$ the drift $f$ depends in a measurable (and almost continuous) in $s/e^{2t}$. This measurability is the source of our final difficulty.

\noindent\textbf{Difficulty 4: measurable nature of the drift.}
The drift $f$, is not continuous. 
However, the non-continuity stems from an explicit source: 
For every $s\in \RR$ we have $u(s).\tix = g_tu(s/e^{2t})g_{-t}.\tix$. 
We can compute the contracting Lyapunov flag of the $g_t$-action on the tangent bundle to $\cM$ at every point $x\in \cM$. This flag depends only measurably on $x$, and the non-measurability of $f$ factors through a continuous map on the value of this flag at the point $u(s/e^{2t})g_{-t}.\tix$ (or rather its image in $\cM$).

Tailoring our ergodic theorems for this weak non-continuity is a constant source of technicality. 

\noindent\textbf{Difficulty 5: Lack of semisimplicity.}
The action on the tangent bundle has a complicated linear algebraic structure. The tangent bundle $T\cM$ can be presented as a codimension $1$ subspace of $\RR^2\otimes T_\RR(\cM)$, and $T_\RR(\cM)_p\subseteq H_{\rm rel}(p)$ sits in an exact sequence 
\[0\to \bU_p \to T_\RR(\cM)_p \to \bW_p \to 0,\]
where $\bU_p$ is a constant real vector bundle coming from the relative part of the relative cohomology, and $W_p$ the image in the absolute cohomology. 

To simplify the arguments of this announcement we will assume 
\begin{assump}\label{assump: linalg}
  The vector bundle $\bU_p$ vanish.
\end{assump}
\section{Ergodic setting}
Let $\cM$ be the minimal affine invariant submanifold of $\cH(\vec k)^1$ containing the support of $\mu$. 

To prove Theorem \ref{thm: main}, it is enough to prove that for one of the three negative time options for negative time behavior holds. Assume that the last two fails, and we will try to prove that $\mu = m_\cM$. 

Assume that assumptions \ref{assump: linalg} hold for $\cM$. Suppose $\dim \cM = 4d-1$. 
For every $p\in \cM$, we can study the expanding and contracting flags $f^\pm(p) = (f_i^\pm(p))_{i=0}^{2d}$ of the bundle $T_\RR(\cM)_p$, i.e., the limit as $t\to \mp\infty$ of the singular flag of the induced transformation $g_t|_{T_\RR(\cM)_p}:T_\RR(\cM)_p\to T_\RR(\cM)_{g_t.p}$. 

\begin{theorem}\label{thm: decomposition}
  For $\mu$-almost every $p$, the limits $f_p^\pm$ are well defined and transversal. 
\end{theorem}
To simplify the measurability Difficulty 4, we assume the following for the exposition:
\begin{assump}\label{assump: continuity}
  The flags $f_p^\pm$ are defined for all $p\in \cM$, depend on $p$ continuously, and intersect transversally for every $p$. 
\end{assump}


Observe that for every $j<2d$ the subbundle $e_1\otimes f_j^+(p)\subseteq T(\cM)_p$ creates a foliation $E_j[p]$ on $\cM$, where the leafs have locally affine structure everywhere, and affine structure for $\mu$-almost every $p$. 
The foliation $E_1$ consists of the leafs of the $u(s)$-action.

We say that the measure $\mu$ is $E_j$-invariant if its leafwise measures are affine, and observe that it is already $E_1$-invariant. 
Assume by induction that $\mu$ is $E_j$-invariant. Our goal is to prove that $\mu$ is also either $E_{i+1}$ or $g_t$-invariant. In the second case, Theorem \ref{thm:eskin-mirzakhani} completes the job. If $i=2d-1$, then we haven't defined $E_{i+1}$ and the only option would be the $g_t$-invariance. However, a possible outcome of the strategy is obtaining invariance in a direction that mixes both $E_{i+1}$ and $g_t$-invariance. We will ignore it for the sake of the introduction. 
The following assumption makes some notations uniform:
\begin{assump}
  The measure $\mu$ is $E_j$-invariant for $j<2d-1$. 
\end{assump}
That way, we can always write $E_{j+1}$ as a goal for more invariance.

\subsection{The infinite measure space}
We can construct a bundle $\pi:\tiF\to \cM$:
For every $p$, let $\tiF_p$ be the collection of bases $(v_i)_{i=1}^{2d}$ for $T_\RR(\cM)_p$ such that $v_i\in f_i^+(p)\cap f_{2d-i+1}^-(p)$. 

The $\tiF = \bigsqcup_{p\in \cM}\tiF_p$ is total space of this bundle.

This basis is unique up to multiplication by scalars, and thus the Haar measure on $(\RR^\times)^{2d}$ gives us a measure $m_{\tiF}(p)$ on $\tiF_p$. 
Thus $\mu$ defines a measure $\timu = \int m_{\tiF}(p)\bd \mu(p)$. 

The $g_t$ action lifts to $\tiF$ in a relatively straightforward way. 
The $u(s)$-action, and more generally, the expanding foliation lifts naturally to $\tiF$: suppose that $p, p'$ lie on the same expanding leaf. 
The flat connection takes $f^+(p)$ to $f^+(p')$ but changes the $f^-(p)$. 

We connect a basis $(v_i)_{i=1}^{2d} \in \tiF_p$ to a basis $(v_i')_{i=1}^{2d} \in \tiF_{p'}$ if the classes in the subquotients $[v_i]\in f^+_i(p)/f^+_{i-1}(p)$ match with the corresponding classes at $p'$. 

This, in particular, lifts the $u(s)$-action to an action on $\tiF$. Moreover, the foliations $E_j$ lift to foliations $\tiE_j$ of $\tiF$. 

We obtain that $\timu$ is $\tiE_j$-invariant. However, it may fail to be ergodic. 
However, to simplify the following discussion, we assume that it is:
\begin{assump}
  The measure $\timu$ is ergodic. 
\end{assump}

\section{Ergodic theorem and drift argument}
We introduce a variation of Hopf's ratio-ergodic theorem. 
For every point $p\in \cM$ denote by $B^{E_j}_1(p)$ the ball of radius $1$ in the $E_j$ leaf of $p$, around $p$, and for $\tip\in \tiFgen$, denote by $B^{\tiE_j}_1(\tip)$ the leaf-ball in the $\tiE_j$ foliation. 

One can consider Lebesgue probability measure $m_{B^{E_j}_1(\tip)}$ and study limits as $t\to \infty$, of the ``ergodic averages'' $g_{t,*}m_{B^{E_j}_1(g_{-t}.\tip)}$. We don't know how to prove an ergodic theorem with this ergodic average. We prove a result that holds only in a density $1$ of scales $t$, but proves also independence with the point in $B^{E_j}_1(\tip)$ in the following sense.

\begin{theorem}\label{thm: erg simp}
  There is a subset $A\subseteq \cM\times \NN$ with such that 
  \[\frac{\mu\times \# (A\cap \cM\times[1,\dots,n])}{n} \xrightarrow{n\to\infty}1\] 
  such that for every sequence $(\tip_i, n_i) \in (\pi\times \Id_\NN)^{-1}A$ with $n_i\to \infty$ and $\tip_i$ all in a compact set and $\pi(g_{-n_i}.\tip_i)$ converge to $q_\infty$, there is a sequence $c_i>0$ (depending on $\tip_i, n_i$) such that we have a weak-$*$ convergence
  \[c_i\int_{B^{E_j}_1(g_{-t}.\tip_i)}\delta_{(\pi(\tip), g_{n_i}.\tip)}\bd m_{B^{E_j}_1(g_{-n_i}.\tip_i)}(\tip)\xrightarrow{i\to \infty}m_{B^{E_j}_1(q_\infty)}\times \timu.\]
\end{theorem}
\section{Applying drift argument}
For $\tip_0, \tip_1 \in \tiFgen$, we use the negative time Bowen distance $D_n^{\rm Bowen}(\tip_0, \tip_1) = \max_{t\in [0,n]}d(g_{-t}\tip_0, g_{-t}\tip_1)$. 
Suppose that $\tip_0, \tip_1$ have $D_n^{\rm Bowen}(\tip_0, \tip_1) < 1$ and for each $i=0,1$, the two measures below are close up to multiplication by a scalar,
\begin{align}\label{eq: close to mu}
  \begin{split}
    &\int_{B^{E_j}_1(g_{-n}.\tip_i)}\delta_{(\pi(\tip), g_{n}.\tip)}\bd m_{B^{E_j}_1(g_{-n}.\tip_i)}(\tip)\\
    &m_{B^{E_j}_1(g_{-n}.\pi(p_i))}\times \mu.
  \end{split}
\end{align}

How can we describe the drift between the two expanded pieces $g_n.B^{E_j}_1(g_{-n}.\tip_i)$ at a point $\tip \in B^{E_j}_1(g_{-n}.\tip_0)$?

This computation has to do with the matrix $g_n|_{T\cM_\tip}$. 
At the local coordinates of $\tip$, the leaf-ball $B^{E_j}_1(g_{-n}.\tip_1)$ looks like a vector coset $N_p$ with linear part $e_1\otimes f_{j}^+(g_{-n}.\tip_1)$. 
To compute the action of $g_n|_{T\cM_\tip}$ on $N_p$, we recall that $g_n|_{T\cM_\tip}$ is diagonalized with the basis 
\[e_k\otimes v_i^\tip,\qquad k=1,2, \,i\le 2d,\]
where $v_i^\tip$ are the vectors describing the point $\tip$. 

It is somewhat technical to show that the expansion of the affine space is controlled by the decomposition its intersection with the vector space spanned by 
\begin{align*}
  e_k\otimes v_i^\tip, \qquad  i>j\text{ if }k=2.
\end{align*}
Note that this is the basis elements not contained in $f_{j}^-(\tip)$. 

In addition, the contribution of each vector varies by a factor of $\Theta(1)$ for almost all $\tip$.
This computation is important: it shows that if $g_t.\tip$ lies in compact part of $\tiF$, that is the vectors $g_t.v_i^\tip = v_i^{g_t.\tip}$ all have size $\Theta(1)$, then with high probability the drift at $g_t.\tip$ is of almost fixed size (provided that $\tip$ lies in a compact subset of $\tiF$). 

The computation will show that the drift (as are the $v_j^\tip$) depend in a continuous way on $\tip$ (by Assumption \ref{assump: continuity}). 
If the fixed size of the drift is $\Theta(1)$, then the closeness of the measure in Eq. \eqref{eq: close to mu} implies that $\timu$ has more invariance. Here we need the first coordinate in this equality because the drift is not constant, but depends on $\tip$. To restrict to a place where the drift is almost constant we need to be able to have equidistribution to $\timu$ with a condition on $\tip$. 

Define thus \emph{the drift metric}, $D_n^{\rm drift}(\tip_0, \tip_1)$ to be the size of the expected drift between the two expanded balls \[g_nB^{E_j}_1(g_{-n}.\tip_0),\quad g_nB^{E_j}_1(g_{-n}.\tip_1). \]
The explicit computation shows that 
\begin{align}\label{eq: D asymp n n+1}
  D_n^{\rm drift} \asymp D_{n+1}^{\rm drift}. 
\end{align}
Also, one can see that it actually depends only on the image in $\cM$ of $\tip_0, \tip_1$, and thus we can plug into it points in $\cM$. 

A final crucial property of the drift metric, is a geometric description of its balls:
Denote by 
\[B^{\rm drift}_n(p, r) = \{p'\in \cM: D_n^{\rm Bowen}(p,p')\le 1, D_n^{\rm drift}(p, p') \le r\}.\]

Then $g_{-n}B^{\rm drift}_n(p, r)$ concentrates in a distance $O(r)$ around 
\[e_2\otimes (f_j(g_{-n}.p)\cap (\bd x_1^p)^{[\perp]}),\] 
were $\bd x_1\in T_\RR\cM_p$ is the vector coming from the corresponding $1$-form on $p$ viewed as a translation surface, and we intersect with its symplectic complement.






In view of the ergodic theorem \ref{thm: erg simp}, we can obtain many pairs of such $\tip, \tip'$. Since none of these cases give drift of size $\Theta(1)$, we deduce the following.
\begin{corollary}\label{cor: basic lemma}
  If $\timu$ is not invariant to more then $E_j$, then for some divergent $C:\NN\to [1,\infty)$ the set $A$ from Theorem \ref{thm: erg simp} satisfies that every pair of points $(p_0,n), (p_1, n)\in A$ with $D_n^{\rm Bowen}(p_0,p_1)\le 1$, 
  \begin{align*}
    D_{n}^{\rm drift}(p_0, p_1)\nin [C(n)^{-1}, C(n)].
  \end{align*}
\end{corollary}
This is analogous to Ratner's Basic Lemma~\cite[Lemma~3.1]{Ratner}, and we will use a similar covering argument to get a contradiction. The reason this corollary is phrased in $\cM$ is a feature of $\timu$ being ergodic. In general the corollary is phrased in $\tiF$, and assumes that $\tip_0, \tip_1$ has same ergodic component.

\section{Covering argument}
Fix $\varepsilon>0$ small, $C>0$ big and $N$ even bigger. 

By Corollary \ref{cor: basic lemma} there is a subset $X_0\subseteq \cM$ with $\mu(X_0) \ge 0.5$ and for every $p\in X_0$ a subset $A_p\subseteq [1,\dots,N]$ with $\#A_p \ge (1-\varepsilon)N$ such that for every $p_0, p_1\in X_0$ and $n\in A_{p_0}\cap A_{p_1}$, if $D_n^{\rm Bowen}(p_0,p_1)\le 1$,  then
  \begin{align*}
    D_{n}^{\rm drift}(p_0, p_1)\nin [C^{-1}, C].
  \end{align*}

Since there are $\sim e^{-N\varepsilon\log \varepsilon}$ different possibilities for $A_p$, 
find some $A\subseteq [1,\dots,N]$ such that 
\[X_A = \{p\in X_0: A_p = A,\,{\rm inj}(p) > \varepsilon,\, {\rm inj}(g_{-N}.p) > \varepsilon\}\]
has $\mu(X_A) \ge \Theta (e^{N\varepsilon\log \varepsilon})$, where ${\rm inj}$ is the injectivity raduis. We can control the injectivity radius by the fact that since $g_{-t}\mu\not\to 0$, there is a uniform non-escape of mass.\footnote{This is not automatic and requires a Margulis function constructed by Eskin Masur~\cite{EskinAsymptotic} and used in Athreya~\cite[Lemma~2.10]{AthreyaQuantitative}. }

Iteratively, for every $n\in [1,\dots, N]$ we cover $X_A$ by $B^{\rm drift}_n(p, 2/C)$ balls, for $p\in X_A$. We keep track on how many balls we have used. 
For $n=1$, we need $O_C(1)$ many balls.
Suppose we have a cover with balls $B^{\rm drift}_n(p, 2/C)$. 
If $n+1\nin A$, we can cover $B^{\rm drift}_n(p, 2/C)$ to $O(1)$-many $B^{\rm drift}_{n+1}(p', 2/C)$. 
If $n+1\in A$, we can obtain a better bound. 

By the property of $A$, for every $p'\in B^{\rm drift}_n(p, 2/C)\cap X_0$ we have 
\[
D^{\rm drift}_{n+1}(p, p') \stackrel{\ref{eq: D asymp n n+1}}{\asymp} 
D^{\rm drift}_{n}(p, p') \le 1/C,
\] 
and then $D^{\rm drift}_{n+1}(p, p') = O(1/C) < C$, and hence $D^{\rm drift}_{n+1}(p, p')\le 1/C$, and for every pair $p', p''\in B^{\rm drift}_n(p, 1/C)$ we have $D^{\rm drift}_{n+1}(p, p') \le 2/C$. 

We still need to obtain Bowen bound. However, since $g_{-{n+1}}B^{\rm drift}_{n}(p, p')$ is concentrated around $e_2\otimes (f_j(g_{-n}.p)\cap (\bd x_1^p)^{[\perp]})$ which expands with volume rate $\sum_{i=2}^j(1-\lambda_i)$, we deduce that these $n$ contributes on (logarithmic) average $e^{\sum_{i=2}^j(1-\lambda_i)}$ many balls. 

Altogether, these steps contribute a factor of $e^{(\#A)\sum_{i=2}^j(1-\lambda_i) (1 + o_N(1))}$ to the number of balls. Altogether, since $\# A \ge (1-\varepsilon)N$ we obtain a cover of $X_A$ with 
\[e^{(\#A)\sum_{i=2}^j(1-\lambda_i) (1 + O(\varepsilon))}\]
many balls $B^{\rm drift}_N(p, 2/C)$. Since $\mu(X_A)\ge \Theta(e^{N \varepsilon\log \varepsilon})$, we deduce that one such ball has measure 
\[\mu(B^{\rm drift}_N(p, 2/C)) \ge e^{-N\sum_{i=2}^j(1-\lambda_i) (1 + o_\varepsilon(1))},\]
and hence 
\[(g_{-n,*}\mu)(g_{-N}B^{\rm Bowen}_N(p, 1)) \ge e^{-N\sum_{i=2}^j(1-\lambda_i) (1 + o_\varepsilon(1))}.\]
This is quite small. 
However, recall that since $p\in X_A$, the point $g_{-N}.p$ has injectivity radius $\ge \varepsilon$.
This injectively embedded ball $B_\varepsilon(p)$ is decomposed to $E_j$ leafs. 
Since the measure $\mu$ has affine leafwise measures, the measure of the Bowen ball $(g_{-n,*}\mu)(g_{-N}B^{\rm Bowen}_N(p, 1))$ can be bounded from above by the measure of its intersections with the $E_j$ leafs. Since volume expansion rate on $E_j$ is $\sum_{i=1}^j(1+\lambda_i)$, we deduce that the bowen ball $(g_{-n,*}\mu)(g_{-N}B^{\rm Bowen}_N(p, 1))$ occupies at most $e^{-N\sum_{i=1}^j(1+\lambda_i)(1+o_\varepsilon(1))}$ of each leaf, and hence it's $\mu$ measure is bounded from above by $e^{-N\sum_{i=1}^j(1+\lambda_i)(1+o_\varepsilon(1))}$. 

This contradicts our lower bound for the measure of the Bowen ball, and thus the assumption that $\mu$ does not have more then $E_j$ invariance, fails. \qed


\begin{thebibliography}{99}

\bibitem{masur1982interval}
H.~Masur,
\href{https://doi.org/10.2307/1971341}{Interval exchange transformations and measured foliations},
Ann. of Math. (2) \textbf{115} (1982), 169--200.

\bibitem{veech1982gauss}
W.~A.~Veech,
\href{https://doi.org/10.2307/1971391}{Gauss measures for transformations on the space of interval exchange maps},
Ann. of Math. (2) \textbf{115} (1982), 201--242.

\bibitem{eskin2018invariant}
A.~Eskin and M.~Mirzakhani,
\href{https://doi.org/10.1007/s10240-018-0099-2}{Invariant and stationary measures for the $\SL(2,\RR)$ action on moduli space},
Publ. Math. Inst. Hautes \'Etudes Sci. \textbf{127} (2018), 95--324.

\bibitem{eskin2015isolation}
A.~Eskin, M.~Mirzakhani and A.~Mohammadi,
\href{https://doi.org/10.4007/annals.2015.182.2.7}{Isolation, equidistribution, and orbit closures for the $\SL(2,\RR)$ action on moduli space},
Ann. of Math. (2) \textbf{182} (2015), 673--721.

\bibitem{forni2021limits}
G.~Forni,
\href{https://doi.org/10.1017/etds.2020.87}{Limits of geodesic push-forwards of horocycle invariant measures},
Ergodic Theory Dynam. Systems \textbf{41} (2021), 2782--2804.

\bibitem{eskin2018algebraichull}
A.~Eskin, S.~Filip and A.~Wright,
\href{https://doi.org/10.4007/annals.2018.188.1.5}{The algebraic hull of the Kontsevich--Zorich cocycle},
Ann. of Math. (2) \textbf{188} (2018), 281--313.

\bibitem{ninesimplicity}
F.~Arana-Herrera, J.~DeWitt, A.~Eskin, V.~Gadre, R.~Guti\'errez-Romo,
Y.~Lima, C.~Matheus, K.~Rafi and S.~Schleimer,
Lyapunov Exponents Beyond Coding, in preparation.

\bibitem{simp1}
A.~Avila and M.~Viana,
\href{https://doi.org/10.1007/s11511-007-0012-1}{Simplicity of Lyapunov spectra: proof of the Zorich--Kontsevich conjecture},
Acta Math. \textbf{198} (2007), 1--56.

\bibitem{IAStalk}
O.~N.~Solan,
\href{https://www.ias.edu/math/events/joint-iaspu-groups-and-dynamics-seminar-42}{Equidistribution of Expanding Horospheres in the Space of Translation Surfaces},
Joint IAS/PU Groups and Dynamics Seminar, January~20, 2026.


\bibitem{Ratner}
M.~Ratner,
\href{https://doi.org/10.1007/BF02391906}{On measure rigidity of unipotent subgroups of semisimple groups},
Acta Math. \textbf{165} (1990), 229--309.


\bibitem{alsaqban2025central}
H.~Al-Saqban and G.~Forni,
\href{https://doi.org/10.5802/jep.297}{A central limit theorem for the Kontsevich--Zorich cocycle},
J. \'Ec. polytech. Math. \textbf{12} (2025), 547--584.

\bibitem{EskinAsymptotic}
A.~Eskin and H.~Masur,
\href{https://doi.org/10.1017/S0143385701001225}{Asymptotic formulas on flat surfaces},
Ergodic Theory Dynam. Systems \textbf{21} (2001), 443--478.

\bibitem{AthreyaQuantitative}
J.~S.~Athreya,
\href{https://doi.org/10.1007/s10711-006-9058-z}{Quantitative recurrence and large deviations for Teichm\"uller geodesic flow},
Geom. Dedicata \textbf{119} (2006), 121--140.

\bibitem{avila2013small}
A.~Avila and S.~Gou\"ezel,
\href{https://doi.org/10.4007/annals.2013.178.2.1}{Small eigenvalues of the Laplacian for algebraic measures in moduli space, and mixing properties of the Teichm\"uller flow},
Ann. of Math. (2) \textbf{178} (2013), 385--442.

\end{thebibliography}
\end{document}